\documentclass{amsart}
\usepackage{amsmath,amsthm}
\usepackage{todonotes}
\usepackage{tikz-cd}

\newcommand{\bbC}{{\mathbb C}}

\newcommand{\bbT}{{\mathbb T}}
\newcommand{\bbN}{{\mathbb N}}

\newcommand{\bbZ}{{\mathbb Z}}

\newcommand{\bu}{\mathbf u}
\newcommand{\bv}{\mathbf v}

\newcommand{\sfU}{\mathsf U}
\newcommand{\bfF}{\mathbf F}
 
\newcommand{\cP}{\mathcal P}

\newcommand{\cU}{\mathcal U}

\newcommand{\cB}{\mathcal B}
\newcommand{\cH}{\mathcal H}
\newcommand{\cK}{\mathcal K}
\newcommand{\cM}{\mathcal M}
\newcommand{\cO}{\mathcal O}
\newcommand{\cQ}{\mathcal Q}

\DeclareMathOperator{\diag}{diag}
\DeclareMathOperator{\Tr}{Tr}
\DeclareMathOperator{\dist}{dist}
\DeclareMathOperator{\Sp}{Sp}
\DeclareMathOperator{\Aut}{Aut}
\DeclareMathOperator{\Fin}{Fin}
\DeclareMathOperator{\id}{id}
\DeclareMathOperator{\findex}{index}

\DeclareMathOperator{\proj}{proj}

\DeclareMathOperator{\HS}{HS}
\DeclareMathOperator{\SL}{SL}

\DeclareMathOperator{\Hom}{Hom}
\DeclareMathOperator{\Ext}{Ext}
\DeclareMathOperator{\KK}{KK}
\DeclareMathOperator{\Extsw}{Ext^s_w}
\DeclareMathOperator{\Extinvw}{Ext^{-1}_w}
\DeclareMathOperator{\Extw}{Ext_w}
\newcommand{\cstar}{$\mathrm{C}^*$}
\newcommand{\cst}{\mathrm{C}^*}

\newtheorem{theorem}{Theorem}[section]
\newtheorem*{theorem*}{Theorem}

\newtheorem*{proposition*}{Proposition}
\newtheorem{lemma}[theorem]{Lemma}
\newtheorem*{lemma*}{Lemma}

\newtheorem*{corollary*}{Corollar}

\newtheorem*{fact*}{Fact}
\theoremstyle{definition}

\newtheorem*{definition*}{Definition}
\newtheorem{claim}[theorem]{Claim}
\newtheorem*{claim*}{Claim}

\newtheorem{theoremi}{Theorem}

\newtheorem{corollaryi}[theoremi]{Corollary}

\title{Automorphisms of the Calkin algebra preserve the Fredholm index}
\author{Ilijas Farah}
\date{\today}
\address{Department of Mathematics and Statistics,
	York University,
	4700 Keele Street,
	Toronto, Ontario, Canada, M3J
	1P3} 
\address{Matemati\v cki Institut SANU\\
	Kneza Mihaila 36\\
	11\,000 Beograd, p.p. 367\\
	Serbia}
\email{ifarah@yorku.ca}
\urladdr{https://ifarah.mathstats.yorku.ca/}

\begin{document}

\begin{abstract}
Every automorphism of the Calkin algebra $\cQ$ preserves the Fredholm index and acts trivially on $\Ext(X)$ for every compact metrizable space~$X$.  This answers two questions of Brown, Douglas and Fillmore from 1973. In particular, two essentially normal operators are unitarily equivalent modulo the compacts if and only if an automorphism of  $\cQ$ carries the image of one to the image of the other. The same property~(T) argument yields a separable, unital, simple, purely infinite \cstar-algebra with $K_0=0$ and $K_1\cong\bbZ$ for which the odd index pairing vanishes identically. 

Finally, every endomorphism   of $\cQ$ induces multiplication by a non-negative integer on $K_1(\cQ)=\bbZ$. 
 \end{abstract}

\maketitle

Let $H$ denote the infinite-dimensional separable Hilbert space, $\cB(H)$ its algebra of bounded linear operators, and $\cK(H)$ the ideal of compact operators. The quotient  $\cQ=\cB(H)/\cK(H)$ is the Calkin algebra and $\pi\colon \cB(H)\to \cQ$ is the quotient map. For brevity, if $a\in \cB(H)$ we then write $\dot a=\pi(a)$. 

The Weyl--von Neumann--Berg--Sikonia theorem (e.g., \cite[\S II.4]{Dav:C*}) implies that if $a$ and~$b$ are normal operators in $\cB(H)$, then $a$ is unitarily equivalent to $b$ modulo the compacts if and only if the essential spectra of $a$ and $b$ (the spectra of $\dot a$ and~$\dot b$ as computed in $\cQ$) coincide.
The problem of characterizing unitary equivalence modulo the compacts of essentially normal operators (i.e., operators $a$ such that $\dot a$ is normal in $\cQ$) inspired the seminal work on extensions of (separable, unital) \cstar-algebras by Brown--Douglas--Fillmore (\cite{BrDoFi:Extensions, BrDoFi:Unitary}). As extensions of $A$ by the compacts can be identified with unital, injective,  *-homomorphisms of $A$ into $\cQ$ (known as Busby invariants), emergence of the BDF theory  resulted in the change of setting from `equivalence modulo the compacts' to `equivalence in the Calkin algebra'. By \cite[p. 63--64]{BrDoFi:Unitary}, if $\dot a$ and $\dot b$ are normal then they are unitarily equivalent (in $\cQ$) if and only if $\Sp(\dot a)=\Sp(\dot b)$ and ($\findex$ denotes the Fredholm index) $\findex (\lambda 1_\cQ-\dot a)=\findex (\lambda 1_\cQ-\dot b)$ for every $\lambda \in \bbC\setminus \Sp(\dot a)$. These conditions are equivalent to $\dot a$ and~$\dot b$ being conjugate by some automorphism of $\cQ$ that does not flip the Fredholm index. Questions of the existence of Fredholm index-flipping automorphisms and outer automorphisms were both raised in 
\cite[Remark~1.6 (ii)]{BrDoFi:Extensions} and \cite[p. 126]{BrDoFi:Unitary}. 
An outer automorphism of $\cQ$ was constructed using the Continuum Hypothesis, CH,  in 
\cite{PhWe:Calkin} and in  \cite{Fa:All} it was proved that forcing axioms imply all automorphisms  are inner (see also \cite[\S 17]{Fa:STCstar}  for simpler proofs of both results).
We answer the original question. 

\begin{theoremi}\label{T.Calkin}
	The Calkin algebra has no  automorphisms that flip the Fredholm index. 
\end{theoremi}

Every known outer automorphism 	of $\cQ$, constructed using CH  or its weakenings (\cite{PhWe:Calkin}, \cite[\S 17.1]{Fa:STCstar}) has the property that its restriction to any separable \cstar-subalgebra of $\cQ$ is implemented by a unitary, and therefore its action on $\Extw(A)$ (see \S\ref{S.Key}), for every separable, unital $A$, is trivial. 
In  \cite[p. 126]{BrDoFi:Unitary} it was asked whether  the induced action of   $\Aut(\cQ)$ on $\Extw(C(X))$  for any compact metrizable space~$X$ is trivial.   Since $C(X)$ is nuclear, the following gives a positive answer. 

\begin{theoremi} \label{T.Ext(C(X))} The action of $\Aut(\cQ)$ on $\Extsw(A)$ by postcomposition is trivial for every separable \cstar-algebra $A$. In particular, this action of $\Aut(\cQ)$ on $\Extw(A)$ is trivial for every separable nuclear \cstar-algebra $A$.  
	\end{theoremi}
	
	This has the following immediate consequence (the second sentence follows because Voiculescu's theorem implies  that every non-unital extension is absorbing). 
	
	\begin{corollaryi}\label{C.Unitary}
		The restriction of any $\Phi\in \Aut(\cQ)$ to any separable nuclear \cstar-subalgebra $A$ of $\cQ$ is implemented by a unitary in $\cQ$. If $A$ is non-unital, then the unitary can be chosen to have a unitary lift in $\cB(H)$. 
	\end{corollaryi}
	
Whether the action of $\Aut(\cQ)$ is trivial on $\Extw(A)$ for every  separable unital~$A$ provably in ZFC (this is true under forcing axioms by \cite{Fa:All})  was asked by Nigel Higson in personal communication (see \cite[\S 4]{farah2025corona} for more information on this and general corona rigidity problems). A positive answer would imply that $\cQ$ does not have any `interesting' automorphisms in any model of ZFC.  Theorem~\ref{T.Ext(C(X))} raises hopes that a question attributed to Sakai, whether isomorphism of coronas of simple, separable, non-unital  \cstar-algebras implies their isomorphism has a positive answer (see \cite[\S 4.4]{farah2025corona}). Under forcing axioms, isomorphisms between coronas of separable \cstar-algebras are trivial in the appropriate sense (\cite{vignati2022rigidity}). 

Our result is contrasted by the fact that  CH  implies the existence of an automorphism of $C(\beta\bbN\setminus \bbN)$ that conjugates the left shift to its inverse (\cite{brian2024does}, stated for the Boolean algebra of projections $\cP(\bbN)/\Fin$). By a famous result of Shelah~(\cite{Sh:Proper}), it is relatively consistent with ZFC that  all automorphisms of $\cP(\bbN)/\Fin$ are `trivial'. See \cite{farah2025corona} for  this and recent progress on rigidity of quotients    in \cstar-algebras, Boolean algebras,  groups, graphs, and other categories.  
It was already known that  if $C(\beta\bbN\setminus \bbN)$ is identified with the atomic masa of $\cQ$, then  such an automorphism cannot be extended to an automorphism of $\cQ$ (\cite[Proposition~17.9.15]{Fa:STCstar}, using~\cite{truss1996recovering}).

A special case of the following  (Theorem~\ref{T.Key}) implies both Theorem~\ref{T.Calkin} and
Theorem~\ref{T.UCT} below, giving a simple example of a  separable, unital, \cstar-algebra that fails Brown's K-homology UCT. 

\begin{theoremi}\label{T.Endo}
	There are separable, unital \cstar-subalgebras $C\leq B\leq \cQ$ such that the image of the unilateral shift $\dot z$ on $H$ belongs to $B$.  Putting  $I(\sigma)=\findex(1+\sigma(\dot z-1))$.  for every *-homomorphism $\sigma\colon B\to \cQ$ (not necessarily unital or injective) we have 
	\[
	\{I(\sigma): \sigma\colon B\to \cQ\text{ is a *-homomorphism}\} =\bbZ_{\leq 0}.
	\] 
\end{theoremi}

The algebra $C$ is a quotient of $\cst(\SL_3(\bbZ))$ taken from 
\cite{wassermann1991c}, as used in \cite{farah2023calkin}.
Theorem~\ref{T.Endo} immediately implies the following strengthening of Theorem~\ref{T.Calkin}. 

\begin{corollaryi}
Every endomorphism   of $\cQ$ induces multplication by a non-negative integer on $K_1(\cQ)=\bbZ$. 
\end{corollaryi}

This answers the question following Theorem 8.8 of \cite{farah2025corona}  about whether the multiplier $\Theta$ can consistently be negative. Each positive integer occurs as a multiplier by finite amplification. Under
forcing axioms,  every unital endomorphism is unitarily equivalent to a finite amplification by \cite{vaccaro2022trivial}. Under CH, even
a unital endomorphism can have multiplier zero (\cite[Example~5.4]{vaccaro2022trivial}). Indeed, by using \cite[Theorem~A]{farah2020calkin} embed  $\cO_2\otimes \cQ$ unitally into $\cQ$. The restriction of this embedding to $1\otimes \cQ$ has a Cuntz pair in the commutant and therefore $[\Phi(\dot z)]=2[\Phi(\dot z)]$ in $K_1(\cQ)$. 

 In addition to basic familiarity with the Calkin algebra (\cite[Part III]{Fa:STCstar}) and ultraproducts of \cstar-algebras, the reader is assumed to have acquaintance with the $\Ext$ functor in the category of separable \cstar-algebras (e.g., \cite{blackadar1998k}, \cite{higson2000analytic}, \cite{Dav:C*}). 

\subsection*{AI Use Declaration}
In September and October 2026, with ChatGPT Astra  I discussed several ideas I had been pursuing for proving or refuting Theorem~\ref{T.Calkin}. Those discussions were inconclusive. After a month’s break dictated by Mother Nature, I returned to the problem. In a brief exchange, Astra sketched the property~(T) argument for the eventual nonpositivity of the corner indices in Lemma~\ref{L.OG} (see~\S\ref{S.ProofMain}) and its application to Theorem~\ref{T.Calkin} (\S\ref{S.ProofCalkin}) and Brown’s K-homology UCT  (Theorem~\ref{T.UCT}, ~\S\ref{S.UCT}).

Subsequently, I  used ChatGPT to review successive drafts and revise the exposition. ChatGPT suggested isolating the half-line of attainable indices as Theorem~\ref{T.Key}. In reviewing the proof (\S\ref{S.Key}), it pointed out that the required unitary conjugacies hold modulo the compacts by the Brown--Douglas--Fillmore theorem. It also suggested the proof of Theorem~\ref{T.Ext(C(X))} using the Cuntz picture of $KK$-theory. I noticed that the proof works in the non-unital case. ChatGPT then pointed out the consequence of Voiculescu’s theorem for the unitary lift in Corollary~\ref{C.Unitary}. 
After being provided with a copy of \cite{wassermann1991c}, ChatGPT supplied a detailed outline  of the proof of Theorem~\ref{T.Endo}.
I checked the
argument and simplified the treatment of nonunital maps. I wrote the paper, including all proofs.  
ChatGPT sketched additional applications, but I decided to call it a day.

I take full responsibility for the contents of this paper, including the proofs and the accuracy of the references.

\subsection*{Acknowledgements} Many thanks to Bruce Blackadar, Stuart White, and Rufus Willett  for helpful critical remarks on the first draft. Special thanks to Andrew Toms who taught me to stop worrying and love the AI. 

\section{The main technical result} \label{S.ProofMain}

Suppose that $\Gamma$ is a property (T) group with inequivalent finite-dimensional irreducible unitary representations $\rho_n\colon \Gamma\to \cB(H_n)$ for $n\in \bbN$. For example,  $\Gamma=\SL_3(\bbZ)$ has property (T)   (\cite[Theorem~4.2.5]{bekka2008kazhdan}) and since it is infinite and residually finite it has infinitely many inequivalent irreducible finite-dimensional representations.  Denoting the infinite-dimensional complex separable Hilbert space by $\ell_2$, let 
\begin{equation}\label{eq.rho}
\begin{split}
H&=\bigoplus_n (H_n\otimes\ell_2),\\
 \rho&=\bigoplus_n (\rho_n\otimes \id_{\ell_2}), \\
p_n&=\proj_{H_n\otimes\ell_2}. 
\end{split}
\end{equation}
For a closed subspace $K$ of $H$ identify $\cB(K)$ with the corner $\proj_K \cB(H)\proj_K$. For each $n$ let $A_n$ be the \cstar-subalgebra of $\cB(H_n\otimes \ell_2)$ generated by the matrix units of $\cB(H_n)$, i.e., $A_n=\cB(H_n)\otimes \id_{\ell_2}$, a unital \cstar-subalgebra of $p_n\cB(H)p_n$. Let 
\begin{equation}\label{eq.C}
\textstyle C_0=\textstyle \cst(\rho(\Gamma))\subseteq \cB(H), \qquad
C=\pi[C_0].
\end{equation}
Since $C_0\cap \cK(H)=\{0\}$, the restriction of the quotient map $\pi$ to $C_0$ is an isomorphism with $C$. Since $\Gamma$ has property (T), the central cover  of $\rho_n$ belongs to $\cst(\Gamma)$ and maps  to $p_n$ for all $n$ (\cite[Theorem~17.2.4]{BrOz:C*}).  Since $p_n$ belong to $C_0$, irreducibility of $\rho_n$ implies that  $A_n=p_nC_0p_n$ is included in $C_0$ for all $n$.   

Fix $n$. 
Let $\tau_n$ denote the normalized trace on $\cB(H_n)$ and let 
\(\HS(H_n,H)\) denote \(\cB(H_n,H)\) equipped with the normalized Hilbert--Schmidt norm
\[
\|T\|_{\HS} =\tau_n(T^*T)^{1/2}. 
\]
On this Hilbert space consider the representation $\sigma_n=\rho\otimes \bar \rho_n$ of $\Gamma$, given by 
\[
\sigma_n(g).T=\rho(g)T \rho_n(g)^*. 
\]

\begin{lemma} \label{L.Invariant} 
The invariant subspace $I_n$ for $\sigma_n$ consists of all operators of the form 
\[
v_{n,\xi}(\zeta)=\zeta\otimes \xi
\]
for $\xi\in \ell_2$, and $\xi\mapsto v_{n,\xi}$ is a linear isometry.  
\end{lemma}
\begin{proof}
	For $\xi\in \ell_2$ we have $\tau_n(v_{n,\xi}^*v_{n,\xi})=\|\xi\|^2$, hence $\xi\mapsto v_{n,\xi}$ is a linear isometry. It remains to identify the range. 
	
Clearly each $v_{n,\xi}$ is invariant. To prove the converse, fix an orthonormal basis~$\eta_j$, for $j\in \bbN$, in $\ell_2$ and define
\(S_{k,j}\in \cB(H,H_k)\) by 
\[
\textstyle S_{k,j}(\zeta\otimes \sum_i\beta_i \eta_i)=\begin{cases}
	\beta_j\zeta, & \text{ if }\zeta\in H_k,\\
	0, & \text{ if $\zeta\in H_l$ for $l\neq k$}. 
\end{cases}
\]
 If $T\in I_n$, then $S_{k,j}T$ intertwines $\rho_n$ and $\rho_k$. Since all $\rho_n$ are irreducible and inequivalent, Schur's Lemma implies that $S_{k,j}T=0$ for $k\neq n$ and $S_{n,j} T=\alpha_{j}1_{H_n}$ for a scalar $\alpha_j$. 
 For $\zeta\in H_n$ we have $T(\zeta)=\sum_j \alpha_j \zeta\otimes \eta_j$. Therefore, $\xi=\sum_j \alpha_j\eta_j$ belongs to $\ell_2$ and $T=v_{n,\xi}$. 
 \end{proof}

Let $d_n=\dim(H_n)$. By \cite[Corollary 3]{wassermann1991c} we have $d_n\to \infty$. 

\begin{lemma}
	\label{L.Projection}
	For $S\in \cB(H)$ and $n\in \bbN$ define $S(n)\in \cB(\ell_2)$ by  
	\[
	S(n)=(\tau_n\otimes \id_{\cB(\ell_2)}) (p_n Sp_n). 
		\] 
	For $\xi\in \ell_2$, the projection of $S v_{n,\xi}$ to $I_n$ is equal to $v_{n,S(n)\xi}$.  
\end{lemma}

\begin{proof}
	Fix $S\in \cB(H)$, $\xi\in \ell_2$, and $v_{n,\eta}$ in $I_n$. 
	Let $\xi_i$, for\footnote{$0\in \bbN$.} $i<d_n$, be an orthonormal basis for~$H_n$ and define $L_i\colon \ell_2\to H$ by $L_i(\zeta)=\xi_i\otimes \zeta$. Identify the corner $p_n \cB(H) p_n$ with $M_{d_n}(\cB(\ell_2))$. Then the entries of $p_n S p_n$ are $L_i^* S L_j$, and 
	\[
	S(n)=\frac 1{d_n}\sum_{i<d_n} L_i^* S L_i. 
	\]
We have 
	\(
	\langle S v_{n,\xi}, v_{n,\eta}\rangle_{\HS}=\frac 1{d_n} \sum_{i<d_n} \langle S L_i\xi, L_i\eta\rangle
	=\langle S(n)\xi,\eta\rangle =\langle v_{n,S(n)(\xi)}, v_{n,\eta}\rangle_{\HS}, 
	\) for all $\eta\in \ell_2$.   
Therefore, $\eta=S(n)\xi$ minimizes $\|Sv_{n,\xi}-v_{n,\eta}\|_{\HS}$. 
\end{proof}

If $a$ belongs to, and is Fredholm in,  a corner $p\cB(H)p$ then $\findex(a)$ denotes the Fredholm index as computed there.
The following is our key technical result. 
\begin{lemma}\label{L.OG} 
	Let $\rho_n, \rho$, and $p_n$, for $n\in \bbN$,  be as in \eqref{eq.rho} and $C$ as in \eqref{eq.C}. 
	If an isometry $w\in \cB(H)$ is such that~$\dot w$ belongs to $\cQ\cap C'$ and $\dot u_n=\dot p_n \dot w\dot p_n$ is a unitary in $\dot p_n\cQ\dot p_n$ for all $n$, then $\findex(p_n w p_n)\leq 0$ for all but finitely many $n$. 
\end{lemma}

\begin{proof}
 Fix an isometry $w$ such that $\dot w\in \cQ\cap C'$ and  $\dot p_n \dot w\dot p_n$ is a unitary in $\dot p_n\cQ\dot p_n$ for all $n$. 
 	Fix a Kazhdan pair \(F,\kappa\) for $\Gamma$ (\cite[Definition~1.1.3]{bekka2008kazhdan}), and for each $n$ let 
	\begin{align*}
		\varepsilon_n&=\max_{g\in F} \|[w,\rho(g)]p_n\|.
	\end{align*}
	 Since $\dot w\in \cQ\cap C'$ and $p_n\to 0$ strongly, we have $\lim_n\varepsilon_n=0$. 

Our goal is to prove that (using the notation from Lemma~\ref{L.Projection})  $w(n)$ 	
is bounded below on $\ell_2$ for all sufficiently large $n$. 
For $g\in F$ and $\xi\in \ell_2$, we have 
\[
\rho(g) w v_{n,\xi} \rho_n(g)^{-1}- w v_{n,\xi}
=[\rho(g), w]p_n v_{n,\xi}\rho_n(g)^{-1}. 
\]
Using the invariance of $v_{n,\xi}$   and $\|T\|_{\HS}\leq \|T\|$, the Hilbert--Schmidt norm of this difference is not greater than $\varepsilon_n \|\xi\|$. 
By  the scaled version of 
 \cite[Proposition 1.1.9]{bekka2008kazhdan}, made explicit in 
\cite[Lemma~1.1]{farah2023calkin} together with  Lemma~\ref{L.Projection}, for $\xi\in \ell_2$  we have   
\[
\| w v_{n,\xi}- v_{n,w(n)(\xi)}\|_{\HS}\leq \frac {\varepsilon_n}\kappa\|\xi\|. 
\]
Since $w^*w=1$ implies $\|w v_{n,\xi}\|_{\HS}=\|\xi\|$,  
by Lemma~\ref{L.Projection} and orthogonality  we have 
\[
\|w(n) \xi\|^2=\|v_{n,w(n)(\xi)}\|_{\HS}^2\geq \|w v_{n,\xi}\|_{\HS}^2-\frac{\varepsilon_n^2}{\kappa^2}\|\xi\|^2
=
\left(1-\frac{\varepsilon_n^2}{\kappa^2}\right)\|\xi\|^2. 
\]
Therefore, $\id_{H_n}\otimes w(n)$ is bounded below on $H_n\otimes\ell_2$  for all sufficiently large $n$. Since $\dot p_n \dot w \dot p_n$ belongs to the corner $\dot p_n(\cQ\cap C')\dot p_n=\pi[p_n (\cB(H_n)\otimes \id_{\ell_2})'p_n]$ and $\id_{H_n}\otimes w(n)$ is the expectation of $p_n w p_n$ to $p_n (\cB(H_n)\otimes \id_{\ell_2})'p_n$, we have $\pi(\id_{H_n}\otimes w(n))=\dot p_n \dot w\dot p_n$. As the latter  is a unitary in this corner, $\id_{H_n}\otimes w(n)$ is (being bounded below)  Fredholm in $\cB(H_n\otimes \ell_2)$, and $\findex(\pi(w(n)))\leq 0$.   
We therefore have 
\(\findex(p_n w p_n)=d_n \findex (w(n))\leq 0\), 
as required. 
\end{proof}

\section{Extensions and proof of Theorem~\ref{T.Key}}\label{S.Key}
Suppose $B$ is a separable \cstar-algebra.
Extensions of $B$ are identified with their Busby invariants, i.e., injective *-homomorphisms, unital if $B$ is unital,  into~$\cQ$. All extensions of $B$ with respect to the equivalence  implemented by unitaries in $\cQ$ form a semigroup denoted $\Extw(B)$ (\cite[\S 15.14.2]{blackadar1998k}).  It is a consequence of Stinespring's theorem that an extension $\sigma$ of $B$ has a cpc (completely positive and contractive) lift if and only if it is invertible, in the sense that there is an extension $\tau$ of $B$ such that $\sigma\oplus\tau$ is the trivial extension. Such extensions are called semisplit. Voiculescu's theorem (\cite{voiculescu1976non}, \cite[Theorem~15.12.3]{blackadar1998k}) implies that with respect to the equivalence  implemented by unitaries in $\cQ$, they form a group, denoted 
$\Extsw(B)$, whose unit element is the trivial extension.

We now prove the special case of Theorem~\ref{T.Endo} that implies Theorem~\ref{T.Calkin}, Theorem~\ref{T.Ext(C(X))}, and Corollary~\ref{C.Unitary}. 

\begin{theorem}\label{T.Key}
	There are separable \cstar-subalgebras $C\leq B\leq \cQ$ such that the unilateral shift $\dot z$ on $H$ belongs to $B$ and  
	\[
	\{\findex(\sigma(\dot z)): \sigma\in \Extw(B), [\sigma |_C]=0\} =\bbZ_{\leq 0}. 
	\]
\end{theorem}

\begin{proof}
Let $C,\rho_n,\rho$ and $p_n$, for $n\in \bbN$,  be as in Lemma~\ref{L.OG}. With  $H=\bigoplus_n H_n\otimes  \ell_2$ as  in \eqref{eq.rho}, let 
 $s$ be the unilateral shift on $\ell_2$, and let $v=\sum_n \id_{H_n}\otimes s$ and $s_n= \id_{H_n} \otimes s+(1-p_n)$. Then $s_n$ is Fredholm with $\findex(s_n)=-d_n$ and   $\dot v\in \cQ\cap C'$.  Let $z$ be the unilateral shift on some orthonormal basis in $H$. For each~$n$, by the second part of \cite[Corollary~16.2.2]{blackadar1998k} we can fix a unitary $\dot u_n$ in $\cQ$ such that $\dot u_n \dot z^{d_n} = \dot s_n \dot u_n$ and let (with some redundancy) $B=\cst(C,\dot v, \dot z, \dot s_n, \dot u_n:n\in \bbN)$. 
  We need to prove
	\(\{\findex(\sigma(\dot z)): \sigma\in \Extw(B), [\sigma |_C]=0\} =\bbZ_{\leq 0}\). 
	For the converse inclusion,     $\findex(\id_B^{\oplus n}(\dot z))=-n$ for $n\geq 1$, and the trivial extension of $B$ realizes $0$. 

For the direct inclusion, 
 fix $\sigma\in \Extw(B)$ such that $[\sigma|_C]=0$. 
 We may assume $\sigma|_C=\id_C$. 
 Since $\dot v$ is a proper isometry in the relative commutant of $C$, so is $\sigma(\dot v)$. The latter can therefore be lifted to a proper isometry in $\cB(H)$.  Hence Lemma~\ref{L.OG} implies 
$\findex(\dot p_n \sigma(\dot v)\dot p_n)\leq 0$ for all large enough $n$. This in turn implies $\findex(\sigma(\dot z)) =\frac 1{d_n} \findex(\dot p_n \sigma(\dot v)\dot p_n)\leq 0$, as required. 
\end{proof}

\section{Automorphisms of $\cQ$}\label{S.ProofCalkin}

\begin{proof}[Proof of Theorem~\ref{T.Calkin}] 
	Fix $\Phi\in \Aut(\cQ)$.
	Let $C\leq B\leq \cQ$ be as in Theorem~\ref{T.Key}. 
	Since~$\Phi$ induces an automorphism of $\Extw(C)$,  the extension of~$C$ given by composing the trivial one with $\Phi$ is a neutral element in $\Extw(C)$, and is therefore by Voiculescu's theorem  unitarily equivalent to the original trivial extension.  Composing $\Phi$ with an inner automorphism does not affect the action of $\Phi$ on $K_1(\cQ)$ and we may therefore assume that the restriction of $\Phi$ to $C$ is the identity. By Theorem~\ref{T.Key}, $\Phi$ preserves the Fredholm index of the unilateral shift, and therefore of all Fredholm operators. 
\end{proof}

\begin{proof}[Proof of Theorem~\ref{T.Ext(C(X))}]
All external references in this proof are to \cite{blackadar1998k}. We write $\cK$ for $\cK(H)$.  Fix $\Phi\in \Aut(\cQ)$. 
We need to prove that the restriction of the automorphism $\Phi_A$ of $\Extw(A)$ given by $[\sigma ]\mapsto [\Phi\circ \sigma]$ to $\Extinvw(A)$ is trivial for every separable $A$. Theorem~\ref{T.Calkin} gives $\Phi_{C(\bbT)}=\id$. 
By 15.6.4 and 15.14.2, $\Extw(A)$ is isomorphic to $\Ext(A,\bbC)$, the semigroup of all extensions of $A$ with $\cK$  that are not necessarily unital or injective, with respect to the stable strong unitary equivalence. Moreover, by the second paragraph of 15.12.3, every equivalence class of $\Ext(A,\bbC)$ contains an essential nonunital extension. 
Thus the semigroup $E(A)$ of such extensions with respect to strong unitary equivalence is interchangeable with $\Ext(A,\bbC)$. 
By the second paragraph of 15.12.3, we can present  $E(A)$ as weak unitary classes of non-unital embeddings of $A$ into $\cQ$ (even if $A$ is unital). 
  Allowing arbitrary Busby invariants results in convenient functoriality.  If $f\colon A\to B$ is an injective  *-homomorphism, then $f^*[\sigma]=[\sigma\circ f]$ is a homomorphism $f^*\colon E(B)\to E(A)$.  We have 
	\begin{equation}\label{eq.PhiA}
\Phi_A f^*= f^*\Phi_B. 
	\end{equation}  
	Let $S=C_0(\bbT\setminus \{1\})$. Applying \eqref{eq.PhiA} to the inclusion map $\iota\colon S\to  C(\bbT)$ gives $\Phi_S\iota^*=\iota^*\Phi_{C(\bbT)}=\iota^*$. Since $\iota$ is the unitization map,  $\iota^*$ is surjective, and  $\Phi_S=\id$. Since $S$ is stably isomorphic to $S\otimes \cK$,~17.8.8 implies $\Phi_{S\otimes \cK}=\id$. 
By~18.5.4 and the Bott periodicity (19.2.2), 
\[
\Ext(A,\bbC)^{-1}\cong \KK^1(A,\bbC)\cong \KK(A,S),  
\]
and \eqref{eq.PhiA} continues to hold by naturality. 
We will use the Cuntz quasihomomorphism picture of $\KK$ (17.6.2). 

Fix a separable $A$ and  $x=[\alpha,\beta]$ in $\KK(A,S)$ and let 
\[
B=\{(a,m)\in A\oplus \cM(S\otimes \cK): m-\beta(a)\in S\otimes \cK\}.  
\]
With $i(m)=(0,m)$, $p(a,m)=a$, $f(a)=(a,\alpha(a))$, and $s(a)=(a,\beta(a))$, we have a split exact sequence
\[
\begin{tikzcd}
	0 \arrow{r} & S\otimes \cK \arrow{r}{i} & B \arrow{r}{p}  & A \arrow{r} \arrow[bend left=30]{l}{s}& 0. 
\end{tikzcd}
\]
Let $y=(\gamma,\delta)$ in $\KK(B,S)$ be the splitting morphism associated with $s$ (17.8.4) so that $\gamma(a,m)=m$ and $\delta(a,m)=\beta(a)$. By using the second six-term exact sequence in 19.5.7, we obtain a left split exact sequence
 \[
 \begin{tikzcd}
 	0 \arrow{r} & \KK(A,S)\arrow{r}{p^*}  & \KK(B,S) \arrow{r}{i^*} \arrow[bend left=30]{l}{s^*,f^*} & \KK(S\otimes \cK,S) \arrow{r} & 0. 
 \end{tikzcd}
 \]
   From the definitions we have $s^*y=0$ and  $f^*y=x$, therefore 
   \begin{align*}
   	i^*(\Phi_B(y)-y)&=\Phi_{S\otimes \cK}(i^*y)-i^*y=0\\
   	s^*(\Phi_B(y)-y)&=\Phi_A(s^*y)-s^*y=\Phi_A(0)-0=0. 
   \end{align*}
   Hence $z=\Phi_B(y)-y$ is in $\ker(i^*)\cap \ker(s^*)$. As $z=p^* w$ for some $w\in \KK(A,S)$ and $w=s^*p^*w=s^*z=0$, we have $\Phi_B(y)=y$.   
Therefore,  $\Phi_A(x)=\Phi_A(f^*y)=f^*\Phi_B(y)=f^*y=x$, as required. 
Since $x\in E(A)$ was an arbitrary invertible element, this completes the proof. 
\end{proof}

\section{A counterexample to Brown's K-homology UCT}
\label{S.UCT}

Throughout this section $B$ is a separable, unital \cstar-algebra.
Every $\sigma\in \Extsw(B)$ gives rise to the pairing map $\gamma_\infty(\sigma)\colon K_1(B)\to \bbZ$ by $\gamma_\infty(\sigma)([u])=\findex(\sigma(u))$ (where $\sigma$ is extended to a *-homomorphism from $M_\infty(B)$ into $M_\infty(\cQ)$), see \cite[\S 16.3, Corollary~18.5.4, Corollary~18.10.3]{blackadar1998k}. 
Then~$B$ satisfies Brown's K-homology UCT (\cite{brown1983universal}, also \cite[Theorem~16.3.3]{blackadar1998k} for the commutative case) if the following sequence is exact (here $\Extinvw$, the group of invertible elements in $\Extw$ is the alias for $\Extsw$) 
\begin{equation}\label{eq.UCT}
0\longrightarrow \Ext^1_\bbZ(K_0(B),\bbZ)\longrightarrow \Extinvw(B)\buildrel{\gamma_\infty}\over \longrightarrow \Hom(K_1(B),\bbZ)\longrightarrow 0.
\end{equation}
Note that the UCT of $B$ implies exactness of \eqref{eq.UCT}.  In \cite[Remark~3.27]{willett2024conditional}, Willett asked whether there is a (non-nuclear) counterexample to K-homology UCT (an exact counterexample to bivariant UCT was constructed by Skandalis, \cite{skandalis1988notion}). Although counterexamples have been already found (the papers don't seem to be publicly available), Willett informs me that the one in Theorem~\ref{T.UCT} is particularly nice with particularly nice K-theory.

\begin{theorem}
	\label{T.UCT} There is a separable, unital, \cstar-algebra $B$ which does not satisfy Brown's K-homology UCT. 
\end{theorem}

We first prove a lemma.

\begin{lemma}\label{L.UCT}
	There is a separable, unital, purely infinite and simple  \cstar-algebra $A$ such that $K_1(A)=\bbZ$ and $K_0(A)=0$ but every semisplit extension $\sigma$ of $A$ satisfies $\gamma_\infty(\sigma)=0$. 
	\end{lemma}

\begin{proof} 
	Let $C\leq B\leq \cQ$  be as in Theorem~\ref{T.Key} and let $H=\bigoplus_n H_n\otimes \ell_2$ and $C_0$ be as in its proof. 
		Let $t_{00}$ and $t_{01}$ be isometries that generate a copy of $\cO_2$ in $\cB(\ell_2)$. Then $t_i=\bigoplus_n \id_{H_n}\otimes t_{0i}$, for $i=0,1$, generate a unital copy of $\cO_2$ in $C_0'$. 
	
Let $A$ be a separable elementary submodel\footnote{All required properties of $A$ can also be secured by using  Blackadar's method, \cite[II.8.5]{Black:Operator}.}  of $\cQ$ (\cite[Theorem~2.6.2]{Muenster}) which includes  
	\(B, \dot t_0\), and \(\dot t_1\). 
	Then $A$ inherits first-order properties of $\cQ$ such as being purely infinite and simple (\cite[\S 3.13.7]{Muenster}). This implies that $K_j(A)$ is an elementary submodel of $K_j(\cQ)$ for $j=0,1$ (\cite[Proposition~3.11.2 and Proposition~3.12.2]{Muenster}), and in particular that $K_0(A)=0$ and the inclusion of $K_1(A)$ into $K_1(\cQ)=\bbZ$ is the identity, with the image of the unilateral shift $[\dot z]$ as the generator.

If $\sigma$ is a semisplit extension of $A$, then its restriction $\sigma_0$ to $C$ is also semisplit and $\cst(\sigma(\dot t_0),\sigma(\dot t_1))$ is a unital copy of $\cO_2$ in $\cQ\cap \sigma_0[C]'$. This implies that $\sigma_0$ is an idempotent in the group $\Extsw(C)$, and therefore a trivial extension. We may therefore assume that the restriction of $\sigma$ to $C$ is the identity, and Theorem~\ref{T.Key} implies $\findex(\sigma(\dot z))\leq 0$. Since $\{\findex(\sigma(\dot z)): [\sigma]\in \Extsw(A)\}$ is a subgroup of $\bbZ$,  we conclude that $\gamma_\infty(\sigma)=0$ as required. 
\end{proof}

\begin{proof}
	[Proof of Theorem~\ref{T.UCT}] Let $B$ be the algebra $A$ of Lemma~\ref{L.UCT},  $\gamma_\infty$ vanishes on $\Extinvw(B)$, hence~\eqref{eq.UCT} is not an exact sequence. Since the concrete inclusion of $B$ in $\cQ$ is the identity on~$K_1$, this extension is not semisplit. 
\end{proof}	

The \cstar-algebra $B$ associated with a property (T) group $\Gamma$ as in the proof of Theorem~\ref{T.UCT} cannot be exact. This is because it contains $C=\cst(\rho[\Gamma])$ which is nonexact by the argument of 
\cite[Theorem~6]{wassermann1991c} (also \cite[Theorem~3.16]{wassermann1994exact}). 
%
\section{Proof of Theorem~\ref{T.Endo}}

Compare the following proof with \cite[Lemma~4.2 and Lemma~5.1]{openai2026explicit}.

\begin{proof}[Proof of Theorem~\ref{T.Endo}]
Let $C$ and  $B$ be as in the proof of Theorem~\ref{T.Key}. We will prove that 
 \[
\{I(\sigma): \sigma\colon B\to \cQ\text{ is a *-homomorphism}\} =\bbZ_{\leq 0}. 
\]
 We will freely use notation from the beginning of \S \ref{S.ProofMain} and  the proof of Theorem~\ref{T.Key}.  
In the present proof we write  $\cQ=\cB(K)/\cK(K)$.  Although $K$ is isomorphic to $H$ used to define $C$ and $B$, the choice of notation that distinguishes these two spaces is hopefully beneficial.

Only the direct inclusion requires a proof. 
Fix a *-homomorphism $\sigma\colon B\to \cQ$. We do not assume that $\sigma$ is injective or unital. Note that $I(0)=0$ and  if $\sigma$ is nonzero, by replacing $\cQ$ with the corner $\sigma(1_B)\cQ \sigma(1_B)$ and replacing $K$ with an appropriate closed subspace, we may assume $\sigma$ is unital. 

Since $\Gamma$ has property (T), it has no quotient isomorphic to $\bbZ$ and therefore $\findex(\sigma(\pi(\rho(g))))=0$
for all $g\in \Gamma$. Fix unitaries $\bu_g$ and any $\bv$ in $\cB(K)$   such that $\dot \bu_g=\sigma(\pi(\rho(g)))$ and  $\dot \bv=\sigma(\dot v)$. 
Then for all $g,h$ in $\Gamma$, the operators 
\begin{equation}\label{eq.compact-operators}
\bu_g \bu_h -\bu_{gh}, \qquad [\bu_g,\bv], \qquad \bv^*\bv-1
\end{equation}
are compact. 

Fix a Kazhdan pair $F,\kappa$ for $\Gamma$.
As before, let $\bar \rho_n\colon \Gamma\to \sfU(\bar H_n)$ be the representation conjugate  to $\rho_n$. 
Let, for $n$ and $g\in \Gamma$, 
\begin{align*}
	U_{g,n}&=\bu_g\otimes \bar\rho_n(g),\\
	\Delta_n&=\sum_{g\in F} (U_{g,n}-1)^*(U_{g,n}-1),\\
	V_n&=\bv\otimes 1_{\bar H_n}.  
\end{align*}
Fix a nonprincipal ultrafilter $\cU$ on $\bbN$ and consider ultraproducts of Hilbert spaces and of \cstar-algebras 
\begin{equation*}
\textstyle \cH_\cU=\prod_\cU (K\otimes \bar H_n),\qquad  \cB_\cU=\prod_\cU \cB(K\otimes \bar H_n).
\end{equation*}
 Then $\cB_\cU$ is naturally isometric to a unital \cstar-subalgebra of $\cB(\cH_\cU)$, with which we identify it. Consider the following elements of $\cB_\cU$, given by their representing sequences: 
\begin{equation}\label{eq.UgDeltaW}
U_g=(U_{g,n})_\cU,\qquad 
\Delta=(\Delta_n)_\cU,\qquad V=(V_n)_\cU. 
\end{equation}
For a finite-dimensional subspace $E$ of $K$ let 
$L[E]_\cU=\prod_\cU (E\otimes \bar H_n)$ and let 
\[
\textstyle L=\overline{\bigcup_E L[E]_\cU}. 
\]
This is a closed subspace of $\cH_\cU$. 
Identify $\cB(K)\otimes 1_{\prod_\cU \cB(\bar H_n)}$ and $\cK(K)\otimes 1_{\prod_\cU \cB(\bar H_n)}$  with their diagonal images in $\cB_\cU$. Then for every $a\in \cK(K)$ we have 
\[
\proj_{L^\perp}(a\otimes 1) =(a\otimes 1)\proj_{L^\perp}=0. 
\]
This is because for every $\varepsilon>0$ there is a finite-dimensional subspace $E\leq K$ such that $\max(\|\proj_{E^\perp} a\|, \|a\proj_{E^\perp}\|)\leq \varepsilon$. 
Also, for every $a\in \cB(K)$ and every bounded sequence $(S_n)$ in $\prod_n \cB(\bar H_n)$ we have 
\[
(a\otimes S_n)_\cU L[E]_\cU\subseteq L[aE]_\cU.
\]
By applying this to the adjoints one sees that $(a\otimes S_n)_\cU$ commutes with~$\proj_{L^\perp}$. Again, if in addition $a$ is compact, then the restriction of $(a\otimes S_n)_\cU$ to $L^{\perp}$ vanishes. 
Using compactness of operators in \eqref{eq.compact-operators}, this implies that for all $g,h$ in $\Gamma$, the operators 
\begin{equation}\label{eq.UgUhError}
\begin{split}
	U_g U_h -U_{gh}&=((\bu_g \bu_h-\bu_{gh})\otimes \bar\rho_n(gh))_\cU\\ &=((\bu_g \bu_h-\bu_{gh})\otimes 1)_\cU (1\otimes \bar \rho_n(gh))_\cU 	
	\end{split}
\end{equation}
vanish on $L^\perp$. Since $\bv^*\bv-1$ and all $[\bu_g,\bv]$ are also compact, this observation implies that $V$ as in \eqref{eq.UgDeltaW} is an isometry on $L^\perp$ and that on $L^\perp$ it commutes with all $U_g$. 
By property (T), the Laplacian $\Delta$ has spectral gap on $L^\perp$, 
\begin{equation}
	\label{eq.SpectralGapOnLperp}
\Sp(\Delta|_{L^\perp})\subseteq \{0\}\cup [\kappa^2,\infty). 
\end{equation}
We now need to investigate the behaviour of $\Delta$ on $L$, where we do not have a genuine representation of $\Gamma$.  

\begin{claim}\label{C.DeltaBoundOnL}
	The restriction of $\Delta$ to $L$ is bounded below by $\kappa^2/2$. 
\end{claim}

\begin{proof} 
	Identify $K\otimes \bar H_n$ with $\HS(H_n,K)$, with respect to the Hilbert--Schmidt norm associated with the non-normalized trace $\Tr$, $\|T\|_2^2=\Tr(T^*T)$.  	
	For  $T\in \HS(H_n,K)$  we have $U_{g,n} T =\bu_g T \rho_n(g)^*$ and,  writing $|T|=(T^*T)^{1/2}$, 
	\(
	|U_{g,n} T|=\rho_n(g)|T|\rho_n(g)^*\). 
	By the Araki--Yamagami inequality (\cite[Theorem~1]{araki1981inequality}),   property (T) with
	\cite[Lemma~1.1]{farah2023calkin} applied to conjugation by $\rho_n$ on $\HS(H_n)$ together with Schur's Lemma,  we have ($\dist_2$ is the distance in the $\HS$-norm)
	\begin{equation}\label{eq.Delta2}
	\begin{split}
		\textstyle 2(\Delta_n T|T)&=
	\textstyle 2\sum_{g\in F} \|U_{g,n} T - T\|_2^2\\
&\geq \textstyle	\sum_{g\in F} \|\rho_n(g)|T|\rho_n(g)^*-|T|\|_2^2 \\
&\geq \kappa^2 \dist_2(|T|,\bbC 1_{H_n})^2\\
		&=\textstyle \kappa^2\left(\|T\|_2^2-\frac {(\Tr|T|)^2}{d_n}\right). 
	\end{split}
\end{equation}
	Assume that $(T_n)_\cU$ is in 
		\(
		\prod_\cU \HS(H_n,K)\cong  
	\prod_\cU (K\otimes \bar H_n) \)
and it corresponds to some $\xi\in L[E]_{\cU}$   for a finite-dimensional $E$.  We can choose all $T_n$ with range in $E$.  By the Cauchy--Schwarz inequality we have $(\Tr|T_n|)^2 \leq \dim(E) \|T_n\|_2^2$ for all $n$ and therefore 
by \eqref{eq.Delta2}
\[
\textstyle 2(\Delta_n T_n|T_n)\geq \kappa^2\left (1-\frac {\dim(E)}{d_n}\right)\|T_n\|^2_2. 
\]
Since $\lim_n d_n=\infty$, this gives   $2\|\Delta \xi\|\geq \kappa^2\|\xi\|$. Since $\bigcup_E L[E]_\cU$ is dense in $L$, this completes the proof. 
	\end{proof}
	
	By \eqref{eq.SpectralGapOnLperp} and Claim~\ref{C.DeltaBoundOnL}, the spectral projection $Q$ of $\Delta$ associated with its kernel  belongs to $\cB_\cU$.  Also, $Q$ vanishes on $L$ and its range on $L^\perp$ consists of vectors invariant under all~$U_g$, for $g\in \Gamma$.  Since on $L^\perp$ the isometry $V$ commutes with all~$U_g$, we have $[Q,V]=0$.  
	Therefore 
\(Y=1+ Q(V-1)Q\)
is an isometry. 

In order to have concrete representing sequences for $Q$ and $Y$, fix a continuous $f\colon [0,\infty)\to [0,1]$ such that $f(0)=1$ and $f(t)=0$ for $t\geq \kappa^2/2$ and for $n\in \bbN$ let 
\begin{equation}\label{eq.QnYn}
Q_n=f(\Delta_n),\qquad Y_n=1+Q_n(V_n-1) Q_n
\end{equation}
and note that $Q_n$ is not necessarily a projection. 
Fix $n$. 
Identify $\cB(\bar H_n)$ with $M_{d_n}(\bbC)$. Using the same cutoff $f$, with the original faithful model $C_0$ of $C$ in $\cB(H)$ let in $C_0\otimes M_{d_n}(\bbC)$, 
\[
\textstyle D^0_{g,n}=\rho(g)\otimes \bar\rho_n(g),\qquad 
\delta_n =\sum_{g\in F} (D^0_{g,n}-1)^*(D^0_{g,n}-1),\qquad  q_n=f(\delta_n). 
\]
By property (T), $q_n$ is the projection onto the space of fixed vectors for $\rho\otimes \bar \rho_n$. By Schur's Lemma, the range of $q_n$ is entirely included in the $n$-th block,  $(H_n\otimes \ell_2)\otimes \bar H_n$. 

	As before, let $\xi_i$, for $i<d_n$, be an orthonormal basis for~$H_n$, so that $\bar \xi_i$, for $i<d_n$, is an orthonormal basis for $\bar H_n$. Then, with $\eta_n= d_n^{-1/2} \sum_{i<d_n} \xi_i\otimes \bar \xi_i$,  the space of vectors fixed by $\rho\otimes\bar \rho_n$ is (after interchanging the last two tensor factors) the linear span of 
	\(
	\{\eta_n\otimes \zeta: \zeta\in \ell_2\}\). 
In the bra ket notation, on the $n$-th block $q_n$ is equal to $|\eta_n\rangle \langle \eta_n|\otimes 1_{\ell_2}$. 

With $A_n=\cB(H_n)\otimes \id_{\ell_2}$, the  \cstar-subalgebra of $C_0$  as in \S\ref{S.ProofMain}, the projection to this space is a minimal projection of $A_n\otimes M_{d_n}(\bbC)$. Therefore, $\dot q_n$ is a minimal projection in 
\[
D=\dot A_n\otimes M_{d_n}(\bbC). 
\]
Identify $\cQ(K\otimes \bar H_n)$ with $\cQ\otimes M_{d_n}(\bbC)$
and let $\sigma^{(d_n)}=\sigma\otimes \id_{M_{d_n}(\bbC)}$.
 Together with \eqref{eq.QnYn}, with dots denoting the images in appropriate quotients, functional calculus gives 
 \[
 \dot U_{g,n}=\sigma^{(d_n)}(\dot D^0_{g,n}), \qquad 
 \dot \Delta_n =\sigma^{(d_n)}(\dot \delta_n),\qquad 
 \dot Q_n=f(\dot \Delta_n)=\sigma^{(d_n)}(\dot q_n). 
 \]
For  a projection $\dot r\in D$ let 
\[
\bfF(\dot r)=1+\sigma^{(d_n)} (\dot r((\dot v-1)\otimes 1)\dot r)
\]
so that $\dot Y_n=\bfF(\dot q_n)$. 
Let $\dot r_i$, for $i<d_n$ be minimal projections  in $D$ such that (with $e_{11}$ denoting a minimal projection in $M_{d_n}(\bbC)$, and recalling that $\dot p_n=1_{\dot A_n}$), we have  $\sum_{i<d_n} \dot r_i=\dot p_n\otimes e_{11}$. 
Since $\dot p_n \dot v \dot p_n$ is a unitary in the corner  corresponding to~$\dot p_n$ and $\dot v\otimes 1$ commutes with $D$, all $\bfF(\dot r_i)$, for $i<d_n$,   are unitaries.
 Each $\dot r_i$ is unitarily equivalent to $\dot q_n$ in $D$,  therefore $\bfF(\dot r_i)$ are also unitarily equivalent in the target. Let $\dot c_i\in D$ be a unitary such that $\dot c_i \dot q_n \dot c_i^*=\dot r_i$. Then $\dot w_i=\dot c_i+(1-\dot p_n)\otimes 1$ is a unitary in $B\otimes M_{d_n}(\bbC)$ that commutes with $\dot v\otimes 1$ hence in $\cQ\otimes M_{d_n}(\bbC)$ we have 
 \[
 \bfF(\dot r_i)=\sigma^{(d_n)}(\dot w_i)\dot Y_n \sigma^{(d_n)}(\dot w_i)^*. 
 \]
  This implies $\findex(\bfF(\dot r_i))=\findex(\bfF(\dot q_n))=\findex(\dot Y_n)$. Since the $\dot r_i$ are pairwise orthogonal and commute with $\dot v\otimes 1$, we have 
\[
\textstyle \prod_{i<d_n} \bfF(\dot r_i)=\bfF(\sum_{i<d_n} \dot r_i)=\bfF(\dot p_n\otimes e_{11}). 
\]
This product is equal to a diagonal operator $\diag(\sigma(\dot s_n),1,1,\dots, 1)$  in $\cQ\otimes M_{d_n}(\bbC)$. We therefore have, using the additivity of the Fredholm index and unitary equivalence of $\dot s_n$ with $\dot z^{d_n}$,  
\[
d_n \findex (Y_n)=\findex(\sigma(\dot s_n))=d_n \findex(\sigma(\dot z)). 
\]
Since $(Y_n)_\cU$ is an isometry, $Y_n$ is bounded below for $\cU$ many $n$. Such $Y_n$ is a Fredholm operator with non-positive index, and therefore 
$\findex(\sigma(\dot z))\leq 0$ as required. 
\end{proof}
\bibliographystyle{plain}
\bibliography{ifmainbib}
\end{document}